\ifdefined\XeTeXversion\else
  \ifdefined\pdfoutput\pdfoutput=1\fi
\fi

\documentclass[10pt,a4paper]{article}

\usepackage{iftex}
\usepackage[T1]{fontenc}
\ifPDFTeX
  \usepackage[utf8]{inputenc}
\fi
\usepackage[english]{babel}
\IfFileExists{mlmodern.sty}{\usepackage{mlmodern}}{\usepackage{lmodern}}
\ifXeTeX
  \usepackage[final,protrusion=true]{microtype}
\else
  \usepackage[final,protrusion=true,expansion=true]{microtype}
\fi
\usepackage[
  a4paper,
  top=2.4cm,
  bottom=2.5cm,
  left=2.7cm,
  right=2.7cm,
  footskip=28pt,
  marginparwidth=1.75cm
]{geometry}

\usepackage{setspace}
\usepackage{amssymb,amsthm,mathtools}
\usepackage{etoolbox}
\usepackage{bm}
\allowdisplaybreaks
\numberwithin{equation}{section}
\mathtoolsset{showonlyrefs=false}

\usepackage{xcolor}
\definecolor{linkblue}{RGB}{0,70,150}
\definecolor{citepurple}{RGB}{82,20,160}
\definecolor{edgeblue}{RGB}{32,92,158}
\definecolor{gluered}{RGB}{196,52,45}
\definecolor{vtxblack}{RGB}{30,30,35}

\usepackage{graphicx}
\graphicspath{{figures/}{images/}}
\usepackage{booktabs}
\usepackage{array}
\usepackage{adjustbox}
\usepackage{caption}
\usepackage{subcaption}
\usepackage{float}

\usepackage{tikz}
\usetikzlibrary{
  arrows.meta,
  calc,
  decorations.markings,
  decorations.pathreplacing,
  positioning
}
\tikzset{
  vtx/.style={
    circle,
    fill=vtxblack,
    draw=vtxblack,
    inner sep=1.9pt
  },
  gluevtx/.style={
    circle,
    fill=gluered,
    draw=gluered,
    inner sep=2.1pt
  },
  ed/.style={
    edgeblue,
    line width=1.1pt
  },
  every picture/.style={
    line cap=round,
    line join=round
  }
}

\usepackage{enumitem}
\setlist[itemize]{
  leftmargin=2.2em,
  itemsep=0.15em,
  topsep=0.35em
}
\setlist[enumerate]{
  leftmargin=2.2em,
  itemsep=0.15em,
  topsep=0.35em
}

\author{} 
\usepackage{authblk}

\usepackage{titlesec}

\titleformat{\section}
  {\large\bfseries}
  {\thesection.}
  {0.65em}
  {}

\titleformat{\subsection}
  {\normalsize\bfseries}
  {\thesubsection.}
  {0.65em}
  {}

\titleformat{\subsubsection}
  {\normalsize\itshape}
  {\thesubsubsection.}
  {0.65em}
  {}

\titlespacing*{\section}
  {0pt}
  {2.4ex plus .4ex minus .2ex}
  {1.1ex}

\titlespacing*{\subsection}
  {0pt}
  {1.9ex plus .3ex minus .2ex}
  {0.8ex}

\titlespacing*{\subsubsection}
  {0pt}
  {1.5ex plus .2ex minus .2ex}
  {0.6ex}

\ifdefined\newcounteralias
  \newcommand{\sharedthm}[2]{%
    \newtheorem{#1}[theorem]{#2}%
  }
\else
  \usepackage{aliascnt}
  \newcommand{\sharedthm}[2]{%
    \newaliascnt{#1}{theorem}%
    \newtheorem{#1}[#1]{#2}%
    \aliascntresetthe{#1}%
  }
\fi

\theoremstyle{plain}
\newtheorem{theorem}{Theorem}[section]
\sharedthm{lemma}{Lemma}
\sharedthm{question}{Question}
\sharedthm{proposition}{Proposition}
\sharedthm{corollary}{Corollary}
\sharedthm{conjecture}{Conjecture}
\sharedthm{problem}{Problem}
\sharedthm{observation}{Observation}

\newcounter{proofgroup}

\newtheoremstyle{indentedplain}
  {\topsep}       
  {\topsep}       
  {\itshape}      
  {\parindent}    
  {\bfseries}     
  {.}             
  {0.5em}         
  {}              

\theoremstyle{indentedplain}

\newtheorem{claim}{Claim}[proofgroup]

\AtBeginEnvironment{proof}{\stepcounter{proofgroup}}

\theoremstyle{definition}
\sharedthm{definition}{Definition}
\sharedthm{example}{Example}

\theoremstyle{remark}
\sharedthm{remark}{Remark}
\sharedthm{fact}{Fact}

\makeatletter
\renewenvironment{proof}[1][\proofname]{\par
  \pushQED{\qed}%
  \normalfont \topsep6\p@\@plus6\p@\relax
  \trivlist
  \item[\hskip\labelsep
        \bfseries\upshape
    #1\@addpunct{.}]\ignorespaces
}{%
  \popQED\endtrivlist\@endpefalse
}

\newenvironment{subproof}[1][Proof of the claim]{\par
  \pushQED{\qed}%
  \normalfont \topsep6\p@\@plus6\p@\relax
  \trivlist
  \item[\hskip\labelsep
        \bfseries\upshape
    #1\@addpunct{.}]\ignorespaces
}{%
  \popQED\endtrivlist\@endpefalse
}
\makeatother

\ifXeTeX\PassOptionsToPackage{xetex}{hyperref}\fi
\usepackage[numbers,sort&compress]{natbib}
\usepackage[
  colorlinks=true,
  linkcolor=linkblue,
  citecolor=citepurple,
  urlcolor=linkblue,
  bookmarksnumbered=true,
  bookmarksopen=true
]{hyperref}

\usepackage{bookmark}
\usepackage[nameinlink,noabbrev,capitalise]{cleveref}

\crefname{theorem}{Theorem}{Theorems}
\crefname{lemma}{Lemma}{Lemmas}
\crefname{proposition}{Proposition}{Propositions}
\crefname{corollary}{Corollary}{Corollaries}
\crefname{conjecture}{Conjecture}{Conjectures}
\crefname{problem}{Problem}{Problems}
\crefname{observation}{Observation}{Observations}
\crefname{claim}{Claim}{Claims}
\crefname{case}{Case}{Cases}
\crefname{definition}{Definition}{Definitions}
\crefname{example}{Example}{Examples}
\crefname{remark}{Remark}{Remarks}
\crefname{question}{Question}{Questions}
\crefname{fact}{Fact}{Facts}
\crefname{equation}{equation}{equations}
\crefname{figure}{Figure}{Figures}
\crefname{table}{Table}{Tables}
\Crefname{equation}{Equation}{Equations}

\title{\bfseries\boldmath
A cycle through a matching in a highly connected graph
}

\author[1]{Chengli Li\thanks{Email: lichengli0130@126.com.}}
\author[2]{Feng Liu\thanks{Email: liufeng0609@126.com.}}
\author[3]{Bo Ning\thanks{Email: bo.ning@nankai.edu.cn~(Corresponding author).}}

\affil[1]{School of Mathematical Sciences, South China Normal University, Guangzhou 510631, China}

\affil[2]{School of Mathematical Sciences, Shanghai Jiao Tong University, Shanghai 200240, China}
\affil[3]{College of Computer Science, Nankai University, Tianjin 300350, China}

\date{}

\begin{document}

\maketitle
\thispagestyle{plain}
\vspace{-1.0em}

\begin{abstract}
More than fifty years ago, Lov\'asz and Woodall independently conjectured
that for every $k\geq 1$, if $G$ is a $k$-connected graph and $M$ is a
matching of size $k$ in $G$ such that $k$ is even or $G-M$ is connected,
then $G$ contains a cycle through all edges of $M$. In this paper, we
prove this conjecture.

\medskip

\noindent\textbf{Keywords.}
Matching; cycle; vertex connectivity; Lov\'asz--Woodall conjecture.

\smallskip

\noindent\textbf{2020 Mathematics Subject Classification.}
05C40, 05C70.
\end{abstract}

\section{Introduction}
\label{sec:introduction}

All graphs considered in this paper are finite and simple unless otherwise
specified. We follow standard graph-theoretic terminology and notation
(see~\cite{Bondy2008,West1996}). For a positive integer $k$, let
$[k]=\{1,\ldots,k\}$. For a graph $G$, denote its vertex set by $V(G)$,
its edge set by $E(G)$, its independence number by $\alpha(G)$, and the
degree of $v\in V(G)$ by $d_G(v)$. A graph $G$ is \emph{$k$-connected} if
$|V(G)|\geq k+1$ and deleting fewer than $k$ vertices always leaves a
connected graph. A \emph{matching} is a set of pairwise independent edges,
and a \emph{Hamilton cycle} is a cycle containing all vertices of $G$. For
$F\subseteq E(G)$, let $G-F$ be the graph obtained from $G$ by deleting
the edges in $F$. For an edge $e$, write $V(e)$ for its set of endpoints,
and for $F\subseteq E(G)$, let $V(F)=\bigcup_{e\in F}V(e)$.

Finding a cycle containing prescribed vertices or edges in a highly
connected graph is a well-studied problem. For surveys of related results
on cycles, see Gould~\cite{G} and Li~\cite{Li13}.
A classical result in this direction is due to Dirac~\cite{D}, who proved
that for every integer $k\geq 2$, any $k$ vertices of a $k$-connected
graph lie on a common cycle. Bondy and Lov\'asz~\cite{BL} studied the cycle space generated by cycles
through specified vertices in $k$-connected graphs, and Holton, McKay,
Plummer, and Thomassen~\cite{HMPT} proved that every $3$-connected cubic
graph contains a cycle through any nine given vertices. Combining
connectivity with degree conditions, several authors also studied the
length of cycles through specified vertices. Locke~\cite{Locke} proved that
every $2$-connected graph on $n$ vertices with minimum degree at least $d$
contains a cycle of length at least $\min\{n,2d\}$ through any two given
vertices, and Egawa, Glas, and Locke~\cite{EGL} extended this result to any
$k$ given vertices in a $k$-connected graph ($k\geq 2$) on $n$ vertices
with minimum degree at least $d$. Under average degree conditions, Li,
Ning, and Zhang~\cite{LNZ} proved that every $k$-connected graph
($k\geq 2$) with $n$ vertices and $m$ edges contains a cycle of length at
least $2m/(n-1)$ through any $k-1$ given vertices.

It is natural to ask whether every matching $M$ of size $k$ in a
$k$-connected graph $G$ is contained in a cycle. However, if $k$ is
odd and $M$ is an edge cut of $G$, then no cycle can contain $M$,
since every cycle meets $M$ in an even number of edges. Lov\'asz~\cite{L} and Woodall~\cite{W77}
independently conjectured that this is the only obstruction.

\begin{conjecture}[Lov\'asz~\cite{L}, Woodall~\cite{W77}]
\label{conj:LW}
Let $G$ be a $k$-connected graph, where $k\geq 1$, and let $M$ be a
matching of size $k$ in $G$. If $k$ is even or $G-M$ is connected, then
$G$ contains a cycle containing all edges of $M$.
\end{conjecture}

Berge~\cite{Be} conjectured that every $k$-connected graph $G$ on at least
three vertices contains a Hamilton cycle through any linear forest (a
disjoint union of paths) with at most $k-\alpha(G)$ edges.
Woodall~\cite{W77} observed that this conjecture follows from the weaker
statement that every $(k+1)$-connected graph contains a cycle through any
$k$ independent edges. Higher connectivity avoids the edge-cut obstruction. Woodall~\cite{W77}
proved the existence of such a cycle for $(2k-2)$-connected graphs
($k\geq 2$), Thomassen~\cite{T} improved the connectivity bound to
$(3k-1)/2$, and H\"aggkvist and Thomassen~\cite{HT} proved it whenever any
two vertices incident with $M$ are joined by $k+1$ internally disjoint
paths, confirming both Woodall's weaker conjecture and Berge's conjecture.
If the cyclic order and directions of the $k$ edges are also prescribed,
then higher connectivity is required. A graph on at least $2k$ vertices is
\emph{$k$-linked} if for any $2k$ distinct vertices
$s_1,\ldots,s_k,t_1,\ldots,t_k$, there exist pairwise vertex-disjoint
paths joining $s_i$ and $t_i$ for each $i\in [k]$. Bollob\'as and
Thomason~\cite{BT} proved that every $22k$-connected graph is $k$-linked,
and Thomas and Wollan~\cite{TW} improved this bound to $10k$-connected.

For exact $k$-connectivity, Conjecture~\ref{conj:LW} was known for
$k\leq 5$: $k=1$ characterizes nonbridges, $k=2$ follows from Menger's
theorem, $k=3$ was posed by Lov\'asz as an exercise, $k=4$ was proved
independently by P.~L.~Erd\H{o}s and Gy\H{o}ri~\cite{EG} and by
Lomonosov~\cite{Lom}, and $k=5$ was proved by Sanders~\cite{S}. Since
planar graphs are at most $5$-connected, this settles
Conjecture~\ref{conj:LW} for all planar graphs. Recently, Li, Wang, and
Yang~\cite{LWY} proved that if $G$ is a $k$-connected claw-free graph
(containing no induced $K_{1,3}$) with $k$ even and $M$ is a matching of
size $k$ containing an edge not in any triangle, then $G$ has a cycle
through $M$. Under the exact hypotheses of Conjecture~\ref{conj:LW},
Kawarabayashi~\cite{K} proved that two disjoint cycles always
suffice.

\begin{theorem}[Kawarabayashi~\cite{K}]
\label{thm:kawa}
Let $G$ be a $k$-connected graph, where $k\geq 1$, and let $M$ be a
matching of size $k$ in $G$. If $k$ is even or $G-M$ is connected, then
$M$ is covered by one cycle or by two vertex-disjoint cycles of $G$.
\end{theorem}

Several related results on cycles through prescribed edges or matchings
are also known. Allowing repeated vertices, Knappe and Pitz~\cite{KP}
proved that a connected graph has a closed trail through any set of at
most $k$ prescribed edges if and only if it has no odd edge cut of size at
most $k$. Recent work has also examined cycles of prescribed sign through two
edges in signed graphs~\cite{DN} and Erd\H{o}s--P\'osa-type hitting and
packing properties for cycles through specified elements~\cite{BGGJR}.
Under Ore-type conditions, Berman~\cite{Berman} confirmed H\"aggkvist's
conjecture that every matching lies in a cycle if $d_G(x)+d_G(y)\geq n+1$
for all nonadjacent $x,y$ in an $n$-vertex graph ($n\geq 3$). Recently, Li
and Yang~\cite{LY} proved that every
$2$-connected $k$-regular graph on at most $2k-2$ vertices has a Hamilton
cycle through any two independent edges, and Zhang, Li, and Lou~\cite{Z}
studied alternating Hamilton paths and cycles with respect to a matching,
whose edge-exchange idea motivates Subsection~\ref{sec:exchange}.
Algorithmically, finding cycles through specified elements was studied by
Kawarabayashi~\cite{K08}, Bj\"orklund, Husfeldt, and Taslaman~\cite{BHT},
and Wahlstr\"om~\cite{Wah}.

Given a matching $M$ in a graph $G$, a cycle $C$ of $G$ is called
\emph{good} if every edge $e\in M$ satisfies either $e\in E(C)$ or
$V(e)\cap V(C)=\emptyset$. We prove the following theorem.

\begin{theorem}\label{thm:main}
Let $G$ be a $k$-connected graph with $k\geq 3$, and let $M$ be a matching
of size $k$ in $G$. Suppose that $G$ contains a good cycle using at least
$k/2$ edges of $M$. If $k$ is even or $G-M$ is connected, then $G$
contains a cycle containing all edges of $M$.
\end{theorem}

Together with elementary arguments for $k\leq 2$, Theorem~\ref{thm:kawa}
and Theorem~\ref{thm:main} confirm Conjecture~\ref{conj:LW} in full.

\begin{corollary}\label{cor:LW}
Let $G$ be a $k$-connected graph, where $k\geq 1$, and let $M$ be a
matching of size $k$ in $G$. If $k$ is even or $G-M$ is connected, then
$G$ contains a cycle containing all edges of $M$.
\end{corollary}

\begin{proof}
For $k=1$, $G-M$ is connected, so the unique edge of $M$ is not a bridge
and therefore lies on a cycle of $G$. For $k=2$, subdividing both edges of
$M$ yields a $2$-connected graph, in which the two subdivision vertices
lie on a common cycle. Replacing each path of length two through a
subdivision vertex by the original edge gives a cycle of $G$ containing
$M$. For $k\geq 3$, Theorem~\ref{thm:kawa} covers $M$ by one cycle or by
two vertex-disjoint cycles of $G$. In the former case we are done. In the
latter case, both cycles are good. At least one of them contains at least
$k/2$ edges of $M$, so Theorem~\ref{thm:main} gives a cycle of $G$
containing all edges of $M$.
This completes the proof of Corollary~\ref{cor:LW}.
\end{proof}

The paper is organized as follows. Section~\ref{sec:sketch} outlines the
proof of Theorem~\ref{thm:main}. Section~\ref{sec:prelim} establishes the
preliminary lemmas, and Section~\ref{sec:proof} presents the proof of
Theorem~\ref{thm:main}.

\section{Sketch of the proof}
\label{sec:sketch}

We argue by contradiction. Fix $k\geq 3$ and choose an edge-maximal
counterexample $G$ to Theorem~\ref{thm:main} with matching $M$ of size $k$
on a fixed vertex set. Then for every nonedge $xy\notin E(G)$, $G+xy$
contains a cycle through $M$, and every such cycle contains $xy$.

In Section~\ref{sec:prelim}, we establish several preliminary results.
First, we prove a saturation lemma (Lemma~\ref{lem:sat}), which shows that
every nonempty set $X\subseteq V(G)\setminus V(M)$ with $|N(X)|=k$ is a
clique complete to $N(X)$. Otherwise, for a nonedge $xy$ between $x\in X$
and $(X\cup N(X))\setminus\{x\}$, we take a cycle $C_0$ through $M$ in
$G+xy$ and a $k$-fan $H$ in $G$ from $x$ to $N(X)$. By choosing a path $P$
in $G$ from $x$ that contains every nontrivial component of $C_0-X$ as a
subpath, ends at an endpoint of one of them, and minimizes
$|E(P)\setminus E(H)|$, a single path rotation yields a contradiction.
Second, let $C$ be a good cycle maximizing $q=|E(C)\cap M|$, and let
$p=k-q\geq 1$. We call the $q$ components of $C-M$ segments of $C$, and let
$Z=V(M)\setminus V(C)$, so $|Z|=2p$. We construct a $k$-connected auxiliary
graph $G_1$ on $V_0=V(C)\cup Z$ from $G[V_0]$ by turning the neighborhood
of each component of $G-V_0$ into a clique. Using a generalized hopping
lemma (Lemma~\ref{lem:hop}) and the $k$-connectivity of $G_1$, we prove a
two-cut lemma (Lemma~\ref{lem:cuts}), followed by an endpoint adjustment
observation (Observation~\ref{obs:adjust}).

In Subsections~\ref{sec:reduce}--\ref{sec:noshare}, we prove $p=1$ and
determine the structure around a single omitted edge. Define an auxiliary
graph $G_2$ on $Z$ by joining two vertices whenever they are connected by
an alternating path in $G_1[Z]$ with respect to $M\setminus E(C)$ whose end
edges belong to $M\setminus E(C)$. By Lemma~\ref{lem:cuts} and rerouting
through outside components (Observation~\ref{obs:reroute}), $G_2$ is
complete multipartite (Lemma~\ref{lem:multi}). Double counting with
$k$-connectivity implies that $G_2$ has two parts of size $p$ and
$G_1[Z]=G[Z]$ is bipartite (Lemma~\ref{lem:twoclass}). Applying
Lemma~\ref{lem:sat} and Observation~\ref{obs:adjust} to adjust both
endpoints of a subpath of $C$ then forces $p=1$ (Lemma~\ref{lem:p1}). It
follows that $q=k-1$, so some good cycle omits only one edge $e=ab\in M$.
Applying Lemma~\ref{lem:hop} to the block $H_0$ containing $e$ in its
component of $G-C$ describes the attachments of $H_0$ on $C$
(Lemma~\ref{lem:profile}), and comparing a shortest good cycle omitting $e$
with an exchanged good cycle along unchanged segments shows that
$N(a)\cap N(b)=\emptyset$ (Lemma~\ref{lem:noshare}). Consequently, for
every good cycle $C$ omitting only $e=ab$, $e$ is a bridge of $G-C$, every
segment of $C$ contains at least two neighbors of $a$ or of $b$ but not
both, and the two types of segments appear in equal positive numbers
(Corollary~\ref{cor:bridge}). This implies that $q=k-1$ is even, so $k$ is
odd and $G-M$ is connected.

Finally, in Subsections~\ref{sec:exchange} and~\ref{sec:final}, let
$\mathcal C$ be the family of shortest good cycles omitting one edge of
$M$. For $C\in\mathcal C$ omitting $e=ab$, we color vertices on
$a$-segments with $a$ and vertices on $b$-segments with $b$. Every
bicolored edge $f\in E(C)\cap M$, whose endpoints have different colors,
can be replaced by $e$ to obtain a cycle $C_f\in\mathcal C$ omitting $f$
(Lemma~\ref{lem:switch}). Choose $C\in\mathcal C$ maximizing the number of
bicolored edges. Since $G-M$ is connected, a shortest path in $G-M$ between
the two color classes on $C$ avoids the component of $G-C$ containing $e$
and has nonconsecutive endpoints on $C$. Such a path either yields a cycle
through $M$ directly or can be used to construct two vertex-disjoint
cycles $C_1$ and $C_2$ covering $M$. Splicing $C_1$ and $C_2$ across two
bicolored edges by Lemma~\ref{lem:local} yields a single cycle through $M$,
a contradiction.

\section{Preliminaries}
\label{sec:prelim}

\subsection{Notation and saturation}
\label{sec:sat}

For $X\subseteq V(G)$, let $N_G(X)$ denote the set of vertices in
$V(G)\setminus X$ that have a neighbor in $X$. When the underlying graph is
clear, we write $N(X)$ for $N_G(X)$, and for a subgraph $H$ of $G$ we write
$G-H$ and $N(H)$ for $G-V(H)$ and $N(V(H))$, respectively. Two disjoint
subsets of $V(G)$ are \emph{complete} to each other if every vertex of one
is adjacent to every vertex of the other. For a path $P$ and $x,y\in V(P)$,
let $P[x,y]$ denote the subpath of $P$ between $x$ and $y$, and let
$\overleftarrow P$ denote the reverse of an oriented path $P$. For an
oriented cycle $C$ and $x,y\in V(C)$, let $C[x,y]$ denote the subpath of
$C$ from $x$ to $y$ following the orientation of $C$, with $C[x,x]=x$.

Suppose for a contradiction that Theorem~\ref{thm:main} fails. Fix
$k\geq 3$ and choose a counterexample $G$ with matching $M$ maximizing
$|E(G)|$ on a fixed vertex set. Since adding any nonedge $xy\notin E(G)$
preserves all hypotheses of Theorem~\ref{thm:main}, $G+xy$ contains a cycle
through $M$, and every such cycle must contain $xy$.

\begin{lemma}\label{lem:sat}
If $\emptyset\ne X\subseteq V(G)\setminus V(M)$ and $|N(X)|=k$, then
$X$ is a clique complete to $N(X)$.
\end{lemma}

\begin{proof}
Let $R=N(X)$. Suppose for a contradiction that $xy\notin E(G)$ for some
$x\in X$ and $y\in (X\cup R)\setminus\{x\}$. Then $G+xy$ contains a cycle
$C_0$ through $M$, and $xy\in E(C_0)$. Since $X\cap V(M)=\emptyset$ and
$x\in X\cap V(C_0)$, the nontrivial components of $C_0-X$ are pairwise
vertex-disjoint paths covering $M$. Denote their collection by
$\mathcal P_0$. Since $N_{G+xy}(X)=R$, all endpoints of the paths in
$\mathcal P_0$ belong to $R$.

Since $G$ is $k$-connected, $x\notin R$, and $|R|=k$, Menger's theorem
gives a $k$-fan $H$ in $G$ from $x$ to $R$, consisting of paths $P_r$ from
$x$ to $r\in R$ that share only $x$. Since $N_G(X)=R$, we have
$V(P_r)\setminus\{r\}\subseteq X$ for every $r\in R$. Among all paths in
$G$ starting at $x$ that contain every path in $\mathcal P_0$ as a subpath
and end at an endpoint of some path in $\mathcal P_0$, choose a path $P$
minimizing $|E(P)\setminus E(H)|$. Such a path exists, since following
$C_0-xy$ from $x$ and stopping at the last vertex in
$\bigcup_{P'\in\mathcal P_0}V(P')$ gives a valid path.

Let $r\in R$ be the other endpoint of $P$, and let $v$ be the last vertex
on $P_r$ before $r$ that lies on $P$. If $v=x$, then $P\cup P_r$ is a cycle
in $G$ through $M$, a contradiction. Thus $v\in X\setminus\{x\}$. Orient
$P$ from $x$ to $r$, and let $s$ be the first vertex after $v$ on $P$ that
belongs to a path in $\mathcal P_0$. Since every path in $\mathcal P_0$
appears intact on $P$, $s$ is an endpoint of one of them and $s\ne r$. Set
\[
 P'=P[x,v]\cup P_r[v,r]\cup\overleftarrow{P[s,r]}.
\]
Then $P'$ is also a candidate path. Moreover,
$E(P')\setminus E(P)\subseteq E(H)$, while $P[v,s]$ is removed from $P$.
Since $v\in V(P_r)\setminus\{x,r\}$ and $s\in R\setminus\{r\}$ lie in
different components of $H-x$, $P[v,s]$ contains at least one edge outside
$E(H)$. It follows that $|E(P')\setminus E(H)|<|E(P)\setminus E(H)|$,
contradicting the choice of $P$. This completes the proof of
Lemma~\ref{lem:sat}.
\end{proof}

\subsection{Paths outside a good cycle}
\label{sec:hopping}

Let $q$ be the maximum of $|E(C)\cap M|$ over all good cycles $C$ of $G$,
and let $p=k-q$. Since $k\geq 3$ and $G$ contains a good cycle using at
least $k/2$ edges of $M$, we have $2q\geq k$, $q\geq 2$, and $p\geq 1$. Fix
an oriented good cycle $C$ with $|E(C)\cap M|=q$. The $q$ components of
$C-M$ are called the \emph{segments} of $C$. Each segment is a path of
order at least two with endpoints in $V(M)$ and internal vertices outside
$V(M)$, ordered according to the orientation of $C$.

Let $Z=V(M)\setminus V(C)$, $V_0=V(C)\cup Z$, and $M_0=M\setminus E(C)$.
Then $|Z|=2p$ and $M_0$ is a perfect matching on $Z$. Call the components
of $G-V_0$ \emph{outside components}. A \emph{$V_0$-path} is a path in
$G-M$ with distinct endpoints in $V_0$ and all internal vertices outside
$V_0$. Every $V_0$-path is either a single edge or has all its internal
vertices in one outside component, which we say the path uses.

Let $G_1$ be the graph on $V_0$ obtained from $G[V_0]$ by turning $N_G(H)$
into a clique for every outside component $H$. Equivalently, two distinct
vertices of $V_0$ are adjacent in $G_1$ if and only if they are joined by
an edge of $M$ or by a $V_0$-path. Note that $G_1$ is $k$-connected.
Indeed, if $W\subseteq V_0$ and $|W|<k$, then any two vertices of
$V_0\setminus W$ are joined by a path in $G-W$, and restricting this path
to $V_0$ yields a path between them in $G_1-W$.

An \emph{alternating path} in $G_1[Z]$ is a path whose edges alternate
between $M_0$ and $E(G_1[Z])\setminus M_0$, with both end edges in $M_0$ (a
single edge of $M_0$ is allowed). For $v\in Z$, its \emph{mate} is the
vertex matched to $v$ by $M_0$. Let $S$ and $T$ be disjoint nonempty
subsets of $Z$ such that $S\cup T$ is a union of pairs matched by $M_0$,
and let $M_1$ be the set of edges of $M_0$ outside $S\cup T$.

\begin{observation}\label{obs:lift}
Suppose that every $s\in S$ and $t\in T$ are joined by an alternating path
in $G_1[S\cup T]$. Let $x,y\in V_0\setminus(S\cup T)$ be distinct vertices
joined to $S$ and $T$, respectively, by $V_0$-paths that do not use a
common outside component. Then there is an $(x,y)$-path in $G$ whose
internal vertices in $V_0$ consist of one or more pairs of $S\cup T$
matched by $M_0$, with the corresponding edges of $M_0$ on the path, and
all whose other internal vertices lie in outside components adjacent to
$S\cup T$.
\end{observation}

\begin{proof}
Join the two given $V_0$-paths by an alternating path in $G_1[S\cup T]$
between their endpoints in $S$ and $T$, and replace each nonmatching edge
of this alternating path by a $V_0$-path. If an outside component $H$ is
used more than once, replace the subwalk from the start of the first
$V_0$-path using $H$ to the end of the last $V_0$-path using $H$ by a
single $V_0$-path through $H$. After this replacement, the walk still
alternates between $V_0$-paths and edges of $M_0$, and the outside
components (if any) used at $x$ and $y$ remain distinct. Thus no
replacement produces a single $V_0$-path directly from $x$ to $y$.
Repeating this operation yields the desired $(x,y)$-path in $G$.
\end{proof}

We will apply the following consequence twice. For $U\subseteq V_0$, let
$L_C(U)$ denote the union of the vertex sets of all outside components
adjacent to $U$.

\begin{observation}\label{obs:reroute}
Under the alternating path hypothesis of Observation~\ref{obs:lift},
suppose that two distinct vertices of a segment of $C$ are joined to $S$
and $T$, respectively, by $V_0$-paths. Then there is a good cycle $C'$ with
$E(C')\cap M=E(C)\cap M$ such that $L_{C'}(S)\subsetneq L_C(S)$ and
$L_{C'}(S\cup T)\subsetneq L_C(S\cup T)$. Moreover, every component of
$G-(V(C')\cup Z)$ adjacent to $S\cup T$ is contained in a component of
$G-V_0$ adjacent to $S\cup T$.
\end{observation}

\begin{proof}
The two given $V_0$-paths must use a common outside component $H$.
Otherwise, Observation~\ref{obs:lift} gives a path between their endpoints
on the segment containing at least one edge of $M_0$, and replacing the
subpath between them on the segment yields a good cycle with more than $q$
edges of $M$, a contradiction. Hence both endpoints on the segment are
joined through $H$ to both $S$ and $T$. It follows that every $V_0$-path
from $S\cup T$ to this segment must use $H$, since otherwise we can pair it
with a $V_0$-path through $H$ from the other set to a distinct vertex on
the segment, again contradicting the maximality of $q$.

Choose two consecutive vertices of $N_G(H)$ along this segment, and replace
the subpath of $C$ between them by a path between them whose internal
vertices all lie in $H$, using at least one vertex of $H$. Let $C'$ be the
resulting good cycle, so $E(C')\cap M=E(C)\cap M$. Since the vertices
removed from $C$ have no neighbor in $S\cup T$ or in $L_C(S\cup T)$, no
outside component adjacent to $S\cup T$ gains vertices or merges with
another component. Since $H$ is adjacent to $S$ and loses at least one
vertex, we obtain $L_{C'}(S)\subsetneq L_C(S)$ and
$L_{C'}(S\cup T)\subsetneq L_C(S\cup T)$.
\end{proof}

\subsection{A generalized hopping lemma and two cuts}
\label{sec:twocut}

To treat both multiple omitted edges of $M$ and a single omitted edge in a
unified way, we formulate a generalized version of Woodall's hopping
lemma~\cite{W73,W77} (see also Fan~\cite{Fan85} and Broersma, van den
Heuvel, Jackson, and Veldman~\cite{BHJV96} for classical hopping lemmas on
long cycles in regular graphs).

For the following construction and Lemma~\ref{lem:hop}, let $G$ be any
graph with a matching $M$. Let $C$ be an oriented good cycle of $G$ using
at least one edge of $M$. As before, the segments of $C$ are the
components of $C-M$. Let
$M_1\subseteq M\setminus E(C)$ be a set of matching edges outside $C$. Let
$\mathcal P$ consist of the segments of $C$ and the edges of $M_1$, each
regarded as a path, and set $V(\mathcal P)=V(C)\cup V(M_1)$. Let
$W\subseteq V(G)\setminus V(\mathcal P)$ and $U_0=V(\mathcal P)\cup W$. A
\emph{$U_0$-path} is a path in $G-M$ with distinct endpoints in $U_0$ and
all internal vertices outside $U_0$, so its internal vertices, if any, lie
in a single component of $G-U_0$, which we say the path uses.

Given two initial sets $A_0,B_0\subseteq V(\mathcal P)$, define nested
sequences $(A_i)_{i\geq 0}$ and $(A_i^\circ)_{i\geq 0}$ recursively as
follows. On each segment $P_1$ of $C$ with $|V(P_1)\cap A_i|\geq 2$, let
$I_A(P_1,i)$ be the subpath of $P_1$ between the first and last vertices of
$V(P_1)\cap A_i$. Let $A_i^\circ$ consist of all internal vertices of these
subpaths $I_A(P_1,i)$ together with both endpoints of each edge of $M_1$
having both endpoints in $A_i$. Let $A_{i+1}$ consist of $A_i$ together
with all vertices of $V(\mathcal P)$ joined to $A_i^\circ$ by a $U_0$-path.
Define $(B_i)_{i\geq 0}$, $(B_i^\circ)_{i\geq 0}$, and $I_B(P_1,i)$
similarly from $B_0$. Set $A_{-1}=B_{-1}=A_{-1}^\circ=B_{-1}^\circ=\emptyset$,
and write $A^*=\bigcup_{i\geq 0} A_i$, $A^\circ=\bigcup_{i\geq 0} A_i^\circ$,
$B^*=\bigcup_{i\geq 0} B_i$, and $B^\circ=\bigcup_{i\geq 0} B_i^\circ$. For
$x\in A^*$ and $y\in B^*$, let $\ell_A(x)=\min\{i:x\in A_i\}$ and
$\ell_B(y)=\min\{i:y\in B_i\}$.

\begin{lemma}[Generalized Hopping Lemma]\label{lem:hop}
With the notation above, let $\mathcal H$ be a collection of components of
$G-U_0$ such that
\begin{enumerate}[label=\textup{(\arabic*)}]
\item $A_0\cap V(M_1)=\emptyset$, and no segment of $C$ contains distinct
vertices in $A_0$ and $B_0$,
\item every $H\in\mathcal H$ satisfies either
$N_G(H)\cap V(\mathcal P)\subseteq A_0$ or
$N_G(H)\cap V(\mathcal P)\subseteq B_0$,
\item $G-W$ contains no path $P$ between a vertex $x_0\in A_0$ and a vertex
$y_0\in B_0$ with $\{x_0,y_0\}\not\subseteq A_0\cap B_0$ such that $P$ is
disjoint from every component in $\mathcal H$, contains $E(C)\cap M$, and
contains every edge of $M_1$ meeting $P$.
\end{enumerate}
Then the following statements hold:
\begin{enumerate}[label=\textup{(\roman*)}]
\item no $P_1\in\mathcal P$ contains distinct vertices in $A^*$ and $B^*$,
\item if $xz\in M_1$ satisfies $x\in A^*$ and $z\notin A^*\cup B^*$, then no
$U_0$-path joins $z$ to a vertex $w$ on another $P_1\in\mathcal P$ containing
a vertex of $B^*$ distinct from $w$, and the same holds with $A^*$ and
$B^*$ interchanged.
\end{enumerate}
\end{lemma}

\begin{proof}
First delete all edges of $M\setminus(E(C)\cup M_1)$ from both $G$ and
$M$, replacing each member of $\mathcal H$ by the components into which
it splits. This leaves $G-M$, the segments, the hopping sets and the
union of the forbidden vertex sets unchanged. Each new component inherits
(2), and deleting edges preserves (3). Thus we may assume that
$V(M)\subseteq U_0$. In particular, any two distinct vertices of
$V(\mathcal P)$ with neighbors in the same component of $G-U_0$ are
joined by a $U_0$-path through that component.

Suppose for a contradiction that (i) or (ii) fails. In (i), let $x\in A^*$
and $y\in B^*$ be distinct vertices of $P_1$. In (ii), take $x\in A^*$ and
$y\in (V(P_1)\setminus\{w\})\cap B^*$, or interchange $A^*$ and $B^*$ when
$x\in B^*$. Call the two chosen vertices the $A$-end and the $B$-end
according to their roles, and choose a failure of either kind minimizing
$i+j$, where $i$ is the $\ell_A$-level of the $A$-end and $j$ is the
$\ell_B$-level of the $B$-end. Since no smaller failure of (i) exists, every
$P_2\in\mathcal P$ with $|V(P_2)\cap A_{i-1}|\geq 2$ satisfies
\begin{equation}\label{eq:separation}
 V(P_2)\cap B_j=\emptyset,
\end{equation}
and symmetrically every $P_2\in\mathcal P$ with
$|V(P_2)\cap B_{j-1}|\geq 2$ satisfies $V(P_2)\cap A_i=\emptyset$.

We construct a path $P$ in $G-W$ between the two ends, possibly keeping $C$
as a separate cycle. In (i), if $P_1$ is a segment of $C$, let $P$ be the
$(x,y)$-path on $C$ complementary to $P_1[x,y]$, while if $P_1\in M_1$, let
$P=P_1$ and keep $C$ separate. In (ii), start with $xz$ and a $U_0$-path
from $z$ to $w$, and then continue from $w$ to $y$ in the same way as in
(i).

At each step, the current ends have levels $r\leq i$ on the $A$-side and
$s\leq j$ on the $B$-side. We maintain the following three properties:
\begin{enumerate}[label=\textup{(\alph*)}]
\item $P$ and the separate cycle, if present, are vertex-disjoint subgraphs
of $G-W$ that together contain $E(C)\cap M$, and every edge of $M_1$
meeting $P$ belongs to $P$,
\item every defined $I_A(P_2,r-1)$ appears intact in $P$ or the separate
cycle in either direction, every edge of $M_1$ with both endpoints in
$A_{r-1}$ is unused, and the analogous conditions hold for $B_{s-1}$,
\item no component of $G-U_0$ meeting $P$ belongs to $\mathcal H$ or is
adjacent to $A_{r-1}^\circ\cup B_{s-1}^\circ$.
\end{enumerate}
These properties hold initially. Indeed, in (i), each of $A_{i-1}$ and
$B_{j-1}$ meets $P_1$ in at most one vertex by the minimality of $i+j$. In
(ii), the same holds on $xz$ since $z\notin A^*\cup B^*$. Moreover, on
$P_1$, two vertices of lower level on the side of $x$ would yield a smaller
failure of (i) together with $y$, while two vertices of lower level on the
side of $y$ would yield a smaller failure of (ii) by replacing $y$ with one
of them distinct from $w$. Finally, any component $H$ of $G-U_0$ used
between $z$ and $w$ in (ii) satisfies $H\notin\mathcal H$ by (2) and has no
neighbor in $A_{i-1}^\circ\cup B_{j-1}^\circ$, since otherwise
$z\in A^*\cup B^*$.

Suppose $r>0$, and let $u$ be the current $A$-end (if $r=0$ and $s>0$, we
proceed symmetrically on the $B$-side). Since $\ell_A(u)=r$, there is a
$U_0$-path $P_0$ from $u$ to some vertex $v\in A_{r-1}^\circ$. Let
$P_2\in\mathcal P$ be the member containing $v$. By (b), either
$P_2=vv'\in M_1$ is an unused edge with both endpoints in $A_{r-1}$, or
$P_2$ is a segment of $C$ and $v$ is an internal vertex of an intact
subpath $P_3=I_A(P_2,r-1)$. In the latter case, $u\notin V(P_3)$ since $u$
is an endpoint of $P$ and both endpoints of $P_3$ have level less than $r$.
This implies that $P_0$ is not an edge already in use, and (c) ensures that
the internal vertices of $P_0$ avoid $W$, $P$, and the separate cycle.

If $P_2=vv'\in M_1$, we extend $P$ at $u$ by $P_0\cup vv'$, so that the new
$A$-end is $v'$. Otherwise, orient $P$ starting from $u$, or orient the
separate cycle in either direction if it contains $P_3$. Choose a vertex
$v'\in V(P_3)\cap A^*$ strictly before $v$ on $P_3$ minimizing
$\ell_A(v')$. Such a vertex $v'$ exists since the first vertex of $P_3$
belongs to $A_{r-1}$. Delete the edges and internal vertices of $P_3[v',v]$
and add $P_0$. If $P_3\subseteq P$, this is a path rotation, and if $P_3$
lies on the separate cycle, this merges the separate cycle with $P$. In
both cases, we obtain a path in $G-W$ whose new $A$-end is $v'$ and whose
$B$-end is unchanged.

Let $r'=\ell_A(v')<r$. Clearly, (a) still holds. For (b), in the edge case
we have $v'\notin A_{r'-1}$, while in the subpath case any defined
$I_A(P_2,r'-1)$ is contained in $P_3$ and starts at or after $v$ by the
choice of $v'$. Since $|V(P_2)\cap A_{i-1}|\geq 2$, \eqref{eq:separation}
gives $V(P_2)\cap B_j=\emptyset$, so no subpath or unused edge required on
the $B$-side is affected.

Next, suppose that $P_0$ uses a component $H$ of $G-U_0$. Since $r>0$,
we have $u\notin A_0$, and \eqref{eq:separation} gives $v\notin B_0$.
Hence $H\notin\mathcal H$ by (2). By (a) and (b) before the step, the endpoint
$u$ cannot be internal to an intact interval or incident with an unused
edge of $M_1$. Thus $u\notin A_{r-1}^\circ$. If $H$ had a neighbor in
$A_{r'-1}^\circ$, this neighbor would be distinct from $u$ and joined
to $u$ by a $U_0$-path through $H$, giving $\ell_A(u)\leq r'<r$.
If $H$ had a neighbor in $B_{s-1}^\circ$ distinct from $v$, then
$v\in B_s$. If $v$ itself belonged to $B_{s-1}^\circ$, then
$|V(P_2)\cap B_{s-1}|\geq 2$. Both alternatives contradict
\eqref{eq:separation}. All previously used components still satisfy
(c) since $A_{r'-1}^\circ\subseteq A_{r-1}^\circ$.

Since $r+s$ decreases at each step, this process terminates when $r=s=0$.
At termination, $C$ cannot remain separate, since otherwise the $A$-end
would belong to $A_0\cap V(M_1)$, contradicting (1). If at least one step
was performed, then the last new end lies on a member of $\mathcal P$
disjoint from the opposite initial set by~\eqref{eq:separation} or its
symmetric form. If no step was performed, then (1) rules out (i), so only
(ii) can occur and the endpoint on $xz\in M_1$ lies in $B_0\setminus A_0$
by (1). Therefore, $P$ is a path in $G-W$ between $x_0\in A_0$ and
$y_0\in B_0$ with $\{x_0,y_0\}\not\subseteq A_0\cap B_0$ satisfying all
conditions in (3), a contradiction. This completes the proof of
Lemma~\ref{lem:hop}.
\end{proof}

Now return to the cycle $C$ and the sets $S,T\subseteq Z$ and $M_1$ in
Subsection~\ref{sec:hopping}. We specialize the construction above by
setting $W=S\cup T$, so that $U_0=V_0$ and $U_0$-paths coincide with
$V_0$-paths. Let $A_0$ and $B_0$ be the sets of vertices in
$V(\mathcal P)=V_0\setminus(S\cup T)$ joined by $V_0$-paths to $S$ and $T$,
respectively, and let $\mathcal H$ be the set of all outside components
adjacent to $S\cup T$.

\begin{lemma}\label{lem:cuts}
Suppose that every $s\in S$ and $t\in T$ are joined by an alternating path
in $G_1[S\cup T]$, that $S$ has no neighbor in $V(M_1)$ in $G_1$, and that
no segment of $C$ contains distinct vertices in $A_0$ and $B_0$. Then
$M_1=\emptyset$, $|A^*\setminus A^\circ|=k-|T|$, and
$|B^*\setminus B^\circ|=k-|S|$. Moreover, on each segment of $C$, either
only one of $A^*$ and $B^*$ appears, in at least two vertices, or both
appear at the same single vertex.
\end{lemma}

\begin{proof}
We first verify that Lemma~\ref{lem:hop} applies. Condition (1) holds since
$S$ has no neighbor in $V(M_1)$ in $G_1$ and no segment of $C$ contains
distinct vertices in $A_0$ and $B_0$. Since no edge incident with an
outside component belongs to $M$, every outside component adjacent to $S$
or $T$ joins all its neighbors in $V(\mathcal P)$ by $V_0$-paths to $S$ or
$T$, so (2) holds. Suppose that a path $P$ as in (3) exists between
$x_0\in A_0$ and $y_0\in B_0$ with $\{x_0,y_0\}\not\subseteq A_0\cap B_0$.
Then $x_0\ne y_0$, and any $V_0$-paths from $x_0$ to $S$ and from $y_0$ to
$T$ use only components in $\mathcal H$ and cannot use a common component,
since a common component would imply $\{x_0,y_0\}\subseteq A_0\cap B_0$. By
Observation~\ref{obs:lift}, $P$ can be closed through $S\cup T$ and
$\mathcal H$ into a good cycle containing more than $q$ edges of $M$, a
contradiction. Hence (3) holds, and conclusions (i) and (ii) of
Lemma~\ref{lem:hop} follow.

Let $R_S=S\cup A^\circ$ and $R_T=T\cup B^\circ$. By definition,
$N_{G_1}(R_S)\subseteq T\cup(A^*\setminus A^\circ)$ and
$N_{G_1}(R_T)\subseteq S\cup(B^*\setminus B^\circ)$. Indeed, any edge of
$M$ leaving $R_S$ must join $S$ to $T$, and every other neighbor of $R_S$
in $G_1$ outside $T$ is reached by a $V_0$-path, which puts it in
$A^*\setminus A^\circ$. The inclusion for $N_{G_1}(R_T)$ holds similarly.
Since $G_1$ is $k$-connected, $(R_S\cup R_T)\cap(V(C)\cap V(M))=\emptyset$,
and $|V(C)\cap V(M)|=2q\geq k$, we have $|N_{G_1}(R_S)|\geq k$ and
$|N_{G_1}(R_T)|\geq k$.

On each segment of $C$, only the first and last vertices of $A^*$ lie in
$A^*\setminus A^\circ$ (contributing $1$ if $|V(P_1)\cap A^*|=1$). On each
edge of $M_1$, at most one endpoint lies in $A^*\setminus A^\circ$, since
an edge of $M_1$ with both endpoints in $A^*$ has both endpoints in
$A^\circ$. The same holds for $B^*\setminus B^\circ$. By
Lemma~\ref{lem:hop}(i), each member of $\mathcal P$ contributes at most $2$
to $|A^*\setminus A^\circ|+|B^*\setminus B^\circ|$. Therefore,
\[
 2k\leq |N_{G_1}(R_S)|+|N_{G_1}(R_T)|
 \leq |S|+|T|+2q+2|M_1|=2k.
\]
It follows that equality holds throughout, which yields
$|A^*\setminus A^\circ|=k-|T|$, $|B^*\setminus B^\circ|=k-|S|$, and the
asserted segment types. Suppose for a contradiction that $M_1\ne\emptyset$,
and take $xz\in M_1$. Equality requires one endpoint, say $x$, to lie in
$A^*\cap B^*$ and the other endpoint $z$ to lie outside $A^*\cup B^*$. Then
$z$ has no neighbor in $S\cup T$ in $G_1$. Every other member of
$\mathcal P$ meets $A^*\cup B^*$, and since no edge from $z$ to another
member belongs to $M$, Lemma~\ref{lem:hop}(ii) implies that each other
member of $\mathcal P$ contains at most one neighbor of $z$ in $G_1$. Since
$|M_1|\leq p-1$, we obtain
$d_{G_1}(z)\leq 1+q+(|M_1|-1)\leq k-1$, contradicting the $k$-connectivity
of $G_1$. Thus $M_1=\emptyset$. This completes the proof of
Lemma~\ref{lem:cuts}.
\end{proof}

\subsection{Moving an end of a path}
\label{sec:adjust}

\begin{observation}\label{obs:adjust}
Let $U,F,X$ be pairwise disjoint subsets of $V(G)$ such that
$N(X)\subseteq U\cup F$ and $X$ is complete to $U\cup F$. Let $s\in U$
satisfy $|F\setminus N(s)|\leq |X|$. If $P$ is a path in $G-U$ from
$y\notin X$ to $x\in F$ with $x\ne y$, then $G[V(P)\cup X]$ contains a path
from $y$ to a vertex in $(F\cup X)\cap N(s)\setminus\{y\}$ that retains
every edge of $P$ not incident with $X$.
\end{observation}

\begin{proof}
Suppose for a contradiction that no such path exists. Then $x\notin N(s)$
and $X\subseteq V(P)$, since otherwise $P$ itself works or we can extend
$P$ from $x$ to a vertex in $X\setminus V(P)\subseteq N(s)$. Orient $P$
from $y$ to $x$. The predecessor of $x$ on $P$ lies outside $X$, since
otherwise $P-x$ ends at a vertex in $X\setminus\{y\}\subseteq N(s)$. Hence,
for each $w\in X$, its successor $w^+$ on $P$ belongs to
$(F\cup X)\setminus\{x\}$. Rotating $P$ to
$P[y,w]\cup wx\cup\overleftarrow{P[w^+,x]}$ shows that $w^+\notin N(s)$, so
$w^+\in F\setminus N(s)$. Since $x\in F\setminus N(s)$ and the $|X|$
successors $w^+$ ($w\in X$) are pairwise distinct and different from $x$,
we obtain $|F\setminus N(s)|\geq |X|+1$, a contradiction.
\end{proof}

\section{Proof of \texorpdfstring{Theorem~\ref{thm:main}}{the main theorem}}
\label{sec:proof}

\subsection{Reducing to one omitted edge}
\label{sec:reduce}

For each good cycle $C$ with $|E(C)\cap M|=q$, define a graph $G_2$ on $Z$
by joining two vertices if they are the endpoints of an alternating path in
$G_1[Z]$. Then $M_0\subseteq E(G_2)$. For $t\in Z$, let $R(t)=N_{G_2}(t)$
and $T(t)=\{v\in Z:R(v)=R(t)\}$.

\begin{lemma}\label{lem:multi}
For every good cycle $C$ with $|E(C)\cap M|=q$, $G_2$ is complete
multipartite.
\end{lemma}

\begin{proof}
Since vertices with the same neighborhood in $G_2$ form an independent set,
it suffices to show that $R(t)\cup T(t)=Z$ for every $t\in Z$. Suppose for
a contradiction that $R(t)\cup T(t)\ne Z$ for some pair $(C,t)$. Choose
such a pair $(C,t)$ minimizing $|R(t)|$ and, subject to that, minimizing
$|L_C(R(t))|$. Set $S=R(t)$ and $T=T(t)$. Then $S$ and $T$ are disjoint and
nonempty. Moreover, no vertex $v\in Z$ satisfies $R(v)\subsetneq S$.
Otherwise, $t\notin R(v)$, and the minimality of $|R(t)|$ implies
$R(v)\cup T(v)=Z$, so $t\in T(v)$ and hence $R(v)=R(t)=S$, a contradiction.

We first show that $N_{G_1[Z]}(S)\subseteq T$. Let $xz\in E(G_1[Z])$ with
$x\in S$ and $z\notin S$. Fix an alternating $(t,x)$-path $P_1$ in
$G_1[Z]$. For any $y\in R(z)$, take an alternating $(z,y)$-path $P_2$ in
$G_1[Z]$. If $V(P_1)\cap V(P_2)=\emptyset$, then $xz\notin M_0$ and
$P_1\cup xz\cup P_2$ is an alternating $(t,y)$-path. Otherwise, starting at
$t$ along $P_1$, let $w$ be the first vertex of $P_1$ on $P_2$. Since the
mate of $w$ lies on both $P_1$ and $P_2$, the edge of $M_0$ incident with
$w$ goes forward along $P_1$. Following $P_1$ from $t$ to $w$ and then
following $P_2$ in the direction starting with this edge of $M_0$ gives an
alternating path from $t$ to $z$ or $y$. Since $z\notin S$, we have
$y\in S$ in both cases. This implies that $R(z)\subseteq S$, so $R(z)=S$
and $z\in T$.

Since $M_0\subseteq E(G_2)$, every vertex of $T$ has its mate in $S$, and
$N_{G_1[Z]}(S)\subseteq T$ implies that every vertex of $S$ has its mate in
$S\cup T$. It follows that $S\cup T$ is a union of pairs matched by $M_0$.
Furthermore, every alternating path in $G_1[Z]$ starting in $T$ stays in
$S\cup T$. Indeed, every prefix ending with an edge of $M_0$ ends in $S$,
so its next vertex, if any, lies in $S\cup T$. In particular, every
$s\in S$ and $t'\in T$ are joined by an alternating path in
$G_1[S\cup T]$.

If no segment of $C$ contains distinct vertices in $A_0$ and $B_0$, then
Lemma~\ref{lem:cuts} gives $M_1=\emptyset$ and hence $S\cup T=Z$, a
contradiction. Otherwise, let $C'$ be the good cycle given by
Observation~\ref{obs:reroute}, and denote the corresponding objects for
$C'$ with primes. Note that $Z$ is unchanged, and no vertex of $S$ gains a
neighbor in $G_1'[Z]$. Hence every alternating path in $G_1'[Z]$ starting
at $t$ is also an alternating path in $G_1[Z]$. Indeed, such a path starts
with the unchanged edge of $M_0$ incident with $t$, and after each edge of
$M_0$ the prefix ends in $S$, so the following edge also belongs to
$G_1[Z]$.

It follows that $R'(t)\subseteq S$. Any edge of $M_0$ outside $S\cup T$ has
neither endpoint in $R'(t)$, and its endpoints cannot both lie in the
independent set $T'(t)$. Therefore, $R'(t)\cup T'(t)\ne Z$. If
$R'(t)\subsetneq S$, then $|R'(t)|<|R(t)|$, and if $R'(t)=S$, then
$|L_{C'}(S)|<|L_C(S)|$ by Observation~\ref{obs:reroute}. In either case, we
obtain a contradiction to the choice of $(C,t)$. This completes the proof
of Lemma~\ref{lem:multi}.
\end{proof}

Suppose that each segment of $C$ has either two marked vertices with the
same single label or one marked vertex carrying all labels. A segment of
the latter type is called \emph{common}.

\begin{observation}\label{obs:run}
If two distinct labels appear on noncommon segments, then there exist
consecutive segments $P_1$ and $P_2$, separated by $uv\in M$ with $u$ last
on $P_1$ and $v$ first on $P_2$, such that the first marked vertex $x$ on
$P_1$ and the last marked vertex $y$ on $P_2$ satisfy $x\ne u$, $y\ne v$,
and can be assigned distinct labels. Moreover, if a common segment exists,
we may choose $P_1$ and $P_2$ so that at least one of them is common.
\end{observation}

\begin{proof}
If no segment is common, take two consecutive segments with different
labels. Otherwise, take any maximal run of common segments, together with
the noncommon segments immediately before and after it. Starting just
after the preceding noncommon segment, let $P_2$ be the first segment
whose last marked vertex is not its first vertex. Such a segment exists
since the noncommon segment following the run has two marked vertices.
Its predecessor $P_1$ either has two marked vertices or has its only
marked vertex at its first vertex. In either case the first marked vertex
of $P_1$ is not its last vertex, since every segment has at least two
vertices. At least one of $P_1,P_2$ is common, so we can assign distinct
labels to the two chosen vertices.
\end{proof}

Among all good cycles $C$ with $|E(C)\cap M|=q$, choose one minimizing
$|L_C(Z)|$. Since $M_0\subseteq E(G_2)$, every part of $G_2$ contains at
most one endpoint of each edge of $M_0$, so each part has size at most $p$
and $G_2$ has at least two parts. For each part $U$ of $G_2$, apply the
specialization in Subsection~\ref{sec:twocut} with $S=U$ and
$T=Z\setminus U$. Write $A_i(U)$, $A(U)$, and $A^\circ(U)$ for $A_i$,
$A^*$, and $A^\circ$, respectively, and set $F_U=A(U)\setminus A^\circ(U)$.
By Lemma~\ref{lem:multi}, every $s\in U$ and $t\in Z\setminus U$ are joined
by an alternating path in $G_1[Z]$, and $M_1=\emptyset$. By the choice of
$C$ and Observation~\ref{obs:reroute}, no segment of $C$ contains distinct
vertices in $A_0$ and $B_0$. Therefore, Lemmas~\ref{lem:hop}
and~\ref{lem:cuts} apply to every part $U$ of $G_2$.

\begin{lemma}\label{lem:twoclass}
$G_2$ has two parts $A$ and $B$, each of size $p$, and $G_1[Z]=G[Z]$ is
bipartite with parts $A$ and $B$. Mark the vertices of $F_U$ with label $U$
for each $U\in\{A,B\}$. Then each segment of $C$ is either common or has
two marked vertices with the same label. Moreover, the two labels appear on
equally many noncommon segments, and each appears on at least one noncommon
segment.
\end{lemma}

\begin{proof}
Let $m$ be the number of parts of $G_2$, and set $c_U=|U|$ for each part
$U$. Then $c_U\leq p$ and $m\geq 2$. For each part $U$, give every
vertex of $F_U$ the label $U$.

For distinct parts $U$ and $W$ of $G_2$, monotonicity gives
$A_i(W)\subseteq B_i(U)$, where $B_i(U)$ denotes the set obtained from
$Z\setminus U$. By Lemma~\ref{lem:hop}(i), no segment of $C$ contains
distinct vertices in $A(U)$ and $A(W)$. We claim that for every $i\geq 0$,
\[
 B_i(U)=\bigcup_{W\ne U} A_i(W).
\]
This holds for $i=0$ by definition. If it holds for some $i\geq 0$, then on
every segment containing at least two vertices of $B_i(U)$, all these
vertices belong to $A_i(W)$ for a single part $W\ne U$. Hence taking
interval interiors commutes with the union over $W\ne U$, which gives
$B_i^\circ(U)=\bigcup_{W\ne U}A_i^\circ(W)$ and therefore proves the
equality for $i+1$.

By Lemma~\ref{lem:cuts}, every segment containing at least two vertices of
some $A(U)$ has exactly two marked vertices, both labeled $U$. On every
other segment, all parts mark the same single vertex, since if some part
$U$ did not meet that segment, then $U$ would contribute $0$ and
$Z\setminus U$ would contribute at most $1$ on that segment, contradicting
Lemma~\ref{lem:cuts}. Let $s$ be the number of common segments, and let
$d_U$ be the number of noncommon segments labeled $U$. By
Lemma~\ref{lem:cuts},
\begin{equation}\label{eq:counts}
 s+2d_U=|F_U|=k-(2p-c_U)=q-p+c_U.
\end{equation}
Summing~\eqref{eq:counts} over all $m$ parts and using $\sum_U d_U=q-s$, we
obtain $(m-2)(s-q+p)=0$.

Suppose first that $m\geq 3$. Then $s=q-p$, and~\eqref{eq:counts} gives
$c_U=2d_U\geq 2$ for every part $U$. Moreover, if $c_U<p$, then
$A^\circ(U)=\emptyset$. Indeed, by the recursive definition and the
separation of distinct parts on each segment, we have
$N_{G_1}(A^\circ(U))\subseteq U\cup F_U$ and
$|U\cup F_U|=q-p+2c_U<q+p=k$. If $A^\circ(U)\ne\emptyset$, then $U\cup F_U$
would separate $A^\circ(U)$ from $(V(C)\cap V(M))\setminus F_U$ in $G_1$
(note that $|V(C)\cap V(M)|=2q\geq k>|F_U|$), contradicting the $k$-connectivity
of $G_1$.

Let $A$ be a part of maximum size, and let $Y$ be the set of mates of $A$
under $M_0$. Then $Y$ is an independent set in $G_1$, since an edge of
$G_1$ between two vertices of $Y$ would yield an alternating path of length
$3$ between their mates in $A$. For each $y\in Y$, let $U$ be the part
containing $y$. Then $U\ne A$, and $c_U<p$ since $|A|+c_U\leq 2p$ and
$m\geq 3$. Thus $A^\circ(U)=\emptyset$, which implies
$N_{G_1}(y)\setminus Z\subseteq F_U$. Since $Y$ is independent in $G_1$ and
$|Y|=|A|$, we have
\[
 k\leq d_{G_1}(y)\leq (2p-|A|)+(q-p+c_U)\leq k.
\]
It follows that $|A|=c_U<p$ and every vertex $y\in Y$ is complete to
$Z\setminus Y$ in $G_1$. Since $|A\cup Y|=2|A|<2p$, we can choose an edge
$uv\in M_0$ outside $A\cup Y$. Since $|A|=c_U\geq 2$, we can also choose two
distinct edges $a_1y_1,a_2y_2\in M_0$ with $a_1,a_2\in A$ and
$y_1,y_2\in Y$. Then $a_1y_1uvy_2a_2$ is an alternating path in $G_1[Z]$
between $a_1$ and $a_2$, contradicting that $A$ is independent in $G_2$.

Therefore, $m=2$, and the two parts $A$ and $B$ each have size $p$.
By~\eqref{eq:counts}, $|F_A|=|F_B|=q$ and $d_A=d_B$. If $s=q$, then the $q$
marked vertices on the common segments separate $Z$ from
$V(C)\setminus F_A$ in $G_1$, contradicting $q<k$. Thus $d_A=d_B>0$. Any
edge of $G_1$ inside $A$ or $B$ would yield an alternating path of length
$3$ between two vertices of the other part, so $G_1[Z]$ is bipartite with
parts $A$ and $B$. In particular, every outside component $H$ has at most
one neighbor in $A$ and at most one neighbor in $B$. If $H$ had a neighbor
in $A$ and a neighbor in $B$, then all neighbors of $H$ on $C$ would lie in
$F_A\cap F_B$, giving $|N_G(H)|\leq s+2\leq q<k$. However,
$|V(C)\cap V(M)|=2q>q$, so $N_G(H)$ would separate $H$ from
$(V(C)\cap V(M))\setminus N_G(H)$ in $G$, a contradiction. Hence no outside
component is adjacent to both $A$ and $B$, which implies $G_1[Z]=G[Z]$.
This completes the proof of Lemma~\ref{lem:twoclass}.
\end{proof}

\begin{lemma}\label{lem:p1}
We have $p=1$.
\end{lemma}

\begin{proof}
Suppose for a contradiction that $p\geq 2$. For each $U\in\{A,B\}$ in
Lemma~\ref{lem:twoclass}, let $X_U=A^\circ(U)\cup L_C(U\cup A^\circ(U))$.
We first show that $N_G(X_U)\subseteq U\cup F_U$. By definition of $X_U$,
every vertex of $N_G(X_U)$ lies in $V_0$, and those on $C$ belong to
$A(U)\setminus X_U=F_U$. Moreover, $X_U$ has no neighbor in $Z\setminus U$,
since such a neighbor would either give an outside component adjacent to
both $A$ and $B$ or join a vertex of $A^\circ(U)$ to $Z\setminus U$ by a
$V_0$-path, both of which are impossible by Lemma~\ref{lem:twoclass} and
Lemma~\ref{lem:hop}(i). If $X_U\ne\emptyset$, then since $|U\cup F_U|=p+q=k$
and $(V(C)\cap V(M))\setminus F_U\ne\emptyset$, the $k$-connectivity of $G$
forces $N_G(X_U)=U\cup F_U$. Since $X_U\cap V(M)=\emptyset$,
Lemma~\ref{lem:sat} implies that $X_U$ is complete to $U\cup F_U$. In
particular, $L_C(U\cup A^\circ(U))=\emptyset$, since $p\geq 2$ and no
outside component has two neighbors in $U$. Thus $X_U=A^\circ(U)$. By the
segment classification in Lemma~\ref{lem:twoclass}, we have
$X_A\cap(F_B\cup X_B)=\emptyset$ and $X_B\cap(F_A\cup X_A)=\emptyset$.

For each $U\in\{A,B\}$ and every $s\in U$, we have
$N_G(s)\subseteq (Z\setminus U)\cup F_U\cup X_U$. Since
$d_G(s)\geq k=p+|F_U|$ and $|Z\setminus U|=p$, it follows that
$|F_U\setminus N_G(s)|\leq |X_U|$. By Lemma~\ref{lem:twoclass} and
Observation~\ref{obs:run}, we can choose consecutive segments $P_1$ and
$P_2$ separated by $uv\in M$, with $x\in V(P_1)\setminus\{u\}$ and
$y\in V(P_2)\setminus\{v\}$, such that $x\in F_A$ and $y\in F_B$ (after
swapping $A$ and $B$ if necessary). Then $P=C[y,x]$ avoids $u$ and $v$ and
contains all $q-1$ edges of $(E(C)\cap M)\setminus\{uv\}$.

Since $p\geq 2$, we can choose $s\in A$ and $t\in B$ with $st\notin M_0$.
Since $G_2$ is complete bipartite with parts $A$ and $B$ and
$G_1[Z]=G[Z]$, there is an alternating $(s,t)$-path $P_0$ in $G[Z]$ using at
least two edges of $M_0$. Since $y\in F_B$ and $F_B\cap X_A=\emptyset$,
we may apply Observation~\ref{obs:adjust} to $P$ with $(A,F_A,X_A,s)$.
This moves the endpoint $x$ to a vertex
$x'\in (F_A\cup X_A)\cap N_G(s)$. Since $x'\notin X_B$, applying
Observation~\ref{obs:adjust} again to the reversed path with $(B,F_B,X_B,t)$
moves the endpoint $y$ to a vertex $y'\in (F_B\cup X_B)\cap N_G(t)$. Since $(X_A\cup X_B)\cap V(M)=\emptyset$, both adjustments avoid $Z$, add
no vertex of $V(M)$, and preserve all $q-1$ edges of
$(E(C)\cap M)\setminus\{uv\}$. Combining the adjusted $(y',x')$-path
with $x's$, $P_0$, and $ty'$ produces a good cycle containing at least
$(q-1)+2=q+1$ edges of $M$, a contradiction. This completes the proof of
Lemma~\ref{lem:p1}.
\end{proof}

\subsection{The omitted edge}
\label{sec:component}

By Lemma~\ref{lem:p1}, we have $q=k-1$. Let $C$ be any good cycle omitting
only one edge $e=ab\in M$. Let $H$ be the component of $G-C$ containing
$e$, and let $H_0$ be the block of $H$ containing $e$, where a bridge is
regarded as a block of order $2$. Set $r=|V(H_0)|$. For each $t\in V(H_0)$,
let $H_t$ be the subgraph of $H$ induced by $t$ together with all
components of $H-H_0$ adjacent to $t$. By the block decomposition of $H$,
the vertex sets $V(H_t)$ ($t\in V(H_0)$) partition $V(H)$, each $H_t$ is
connected, and all edges of $H$ between distinct $H_t$ belong to $E(H_0)$.
A vertex of $C$ having a neighbor in $H_0$ is called an \emph{attachment}
of $H_0$.

\begin{lemma}\label{lem:profile}
$H_0$ is a clique, and $N(H_t)\cap V(C)=N(t)\cap V(C)$ for every
$t\in V(H_0)$. Moreover, each segment of $C$ is of one of the following two
types:
\begin{itemize}
\item a \emph{common segment} has a unique attachment, which is adjacent to
every vertex of $H_0$,
\item on a \emph{$t$-segment}, the attachments form a subpath of order at
least $2$, and each attachment has $t$ as its unique neighbor in $H_0$.
\end{itemize}
For every $t\in V(H_0)$, the number of $t$-segments is positive and
independent of $t$. Furthermore, if $r\geq 3$, then $H=H_0$, each
$t\in V(H_0)$ has exactly one $t$-segment, and its attachment subpath is a
single edge.
\end{lemma}

\begin{proof}
We first note that for any distinct $t,s\in V(H_0)$, there is a
$(t,s)$-path in $H_0$ containing $e$. This is immediate when $r=2$. When
$r\geq 3$, subdividing $e$ in the $2$-connected graph $H_0$ yields a
$2$-connected graph, and a $2$-fan from the subdivision vertex to $\{t,s\}$
gives the desired $(t,s)$-path in $H_0$.

Orient $C$, and apply the construction in Subsection~\ref{sec:twocut} with
$M_1=\emptyset$ and $W=V(H)$, so that $\mathcal P$ consists of the $q$
segments of $C$ and $U_0=V(C)\cup V(H)$. For each $t\in V(H_0)$, start from
$A_0(t)=N(H_t)\cap V(C)$, let $A(t)$ and $A^\circ(t)$ denote the resulting
sets $A^*$ and $A^\circ$, and set $F_t=A(t)\setminus A^\circ(t)$.

We claim that for all distinct $t,s\in V(H_0)$, no segment of $C$ contains
distinct vertices in $A(t)$ and $A(s)$. Indeed, any distinct vertices
$x_0\in A_0(t)$ and $y_0\in A_0(s)$ can be joined through $H_t$, $H_0$, and
$H_s$ by a path $P_H$ containing $e$ whose internal vertices all lie in
$H$. Hence no segment of $C$ contains distinct vertices in $A_0(t)$ and
$A_0(s)$, since replacing the subpath between them on that segment by $P_H$
would produce a cycle through $M$. Similarly, $G-V(H)$ contains no path
through $M\setminus\{e\}$ between distinct vertices in $A_0(t)$ and
$A_0(s)$, since closing such a path with $P_H$ would also produce a cycle
through $M$. Applying Lemma~\ref{lem:hop}(i) with $A_0=A_0(t)$,
$B_0=A_0(s)$, and $\mathcal H=\emptyset$ proves the claim.

For each $t\in V(H_0)$, let $X_t$ consist of $(V(H_t)\setminus\{t\})\cup A^\circ(t)$
together with the vertex sets of all components of $G-(V(C)\cup V(H))$
adjacent to $A^\circ(t)$. Then $N(X_t)\subseteq F_t\cup\{t\}$ and
$N(X_t\cup\{t\})\subseteq F_t\cup N_{H_0}(t)$. Indeed, all neighbors of
$X_t\cup\{t\}$ on $C$ lie in $F_t$ by the hopping construction, and no
vertex of $A^\circ(t)$ has a neighbor in $H_s$ for $s\ne t$, since
otherwise that vertex would belong to $A_0(s)\subseteq A(s)$ while its
segment contains at least two vertices of $A(t)$. Since
$(X_t\cup\{t\})\cap(V(C)\cap V(M))=\emptyset$ and $|V(C)\cap V(M)|=2q>k$,
the $k$-connectivity of $G$ implies that
\begin{equation}\label{eq:profile}
 |F_t|\geq k-d_{H_0}(t)\geq q+2-r,
\end{equation}
and if $X_t\ne\emptyset$, then $|F_t\cup\{t\}|\geq k$ since
$X_t\cap V(M)=\emptyset$, which gives $|F_t|\geq k-1=q$.

Mark the vertices of $F_t$ with label $t$ for each $t\in V(H_0)$. By the
separation proved above, every segment with at least two marked vertices
has exactly two marked vertices, and they carry the same single label. Let
$d$ be the number of such segments, and let $L\subseteq V(H_0)$ be the set
of labels occurring on them. Clearly, $|L|\leq d$. If $L\ne V(H_0)$, then
$\bigcup_{t\in V(H_0)\setminus L}V(H_t)$ is nonempty and its neighborhood in
$G$ is contained in $L$ together with the marked vertices on the remaining
$q-d$ segments. Since each of those $q-d$ segments has at most one marked
vertex, this neighborhood has size at most $|L|+(q-d)\leq q<k$. Since
$|V(C)\cap V(M)|=2q>q$, this contradicts the $k$-connectivity of $G$. Thus
$L=V(H_0)$, so $d\geq r$ and
\[
 r(q+2-r)\leq\sum_{t\in V(H_0)}|F_t|
 \leq 2d+r(q-d)=r(q+2-r)-(r-2)(d-r).
\]
It follows that equality holds throughout. By~\eqref{eq:profile}, $H_0$ is
a clique and $|F_t|=q+2-r$ for every $t\in V(H_0)$. Moreover, each of the
remaining $q-d$ segments has a unique marked vertex carrying all labels in
$V(H_0)$. Consequently, each label $t\in V(H_0)$ appears on the same
positive number of segments among the $d$ noncommon segments.

It remains to show that $N(H_t)\cap V(C)=N(t)\cap V(C)=F_t\cup A^\circ(t)$
for every $t\in V(H_0)$.
If $r\geq 3$, then $d=r$ and $|F_t|=q+2-r<q$, which forces $X_t=\emptyset$.
This implies that $H=H_0$, $A^\circ(t)=\emptyset$, and
$F_t=A(t)=A_0(t)=N(t)\cap V(C)$, so the two marked vertices on each
$t$-segment are consecutive on $C$.

Suppose now that $r=2$, and write $V(H_0)=\{t,t'\}$. Then $|F_t|=q$. If
$X_t\ne\emptyset$, then $N(X_t)=F_t\cup\{t\}$ by $k$-connectivity, and
Lemma~\ref{lem:sat} implies that $X_t$ is complete to $F_t\cup\{t\}$. Since
$N(t)\subseteq X_t\cup F_t\cup\{t'\}$ and $d_G(t)\geq k=q+1$, we obtain
$|F_t\setminus N(t)|\leq |X_t|$ (which also holds when $X_t=\emptyset$).
Suppose for a contradiction that $tz\notin E(G)$ for some $z\in F_t$. Then
$G+tz$ contains a cycle through $M$ that uses both $tz$ and $e=tt'$.
Deleting $t$ from this cycle gives a $(t',z)$-path in $G-\{t\}$ containing
$M\setminus\{e\}$. Applying Observation~\ref{obs:adjust} with $U=\{t\}$,
$F=F_t$, $X=X_t$, and $s=t$ replaces $z$ by a neighbor of $t$ while
preserving $M\setminus\{e\}$ (since $X_t\cap V(M)=\emptyset$). Closing the
resulting path through $t$ and $e=tt'$ yields a cycle in $G$ through $M$, a
contradiction. Therefore, $F_t\subseteq N(t)\cap V(C)$, and since
$A^\circ(t)\subseteq X_t\subseteq N(t)$ as well, we conclude that
\[
 N(t)\cap V(C)\subseteq A_0(t)\subseteq A(t)
  \subseteq F_t\cup A^\circ(t)\subseteq N(t)\cap V(C).
\]
Thus equality holds throughout, which establishes the asserted description
of all segments. This completes the proof of Lemma~\ref{lem:profile}.
\end{proof}

\subsection{Common neighbors}
\label{sec:noshare}

\begin{lemma}\label{lem:noshare}
If some good cycle omits only $e=ab\in M$, then $N(a)\cap N(b)=\emptyset$.
\end{lemma}

\begin{proof}
Choose a shortest good cycle $C$ omitting only $e$, and keep the notation
of Lemma~\ref{lem:profile}. On each $t$-segment of $C$, mark the first and
last attachments with label $t$, and on each common segment mark its unique
attachment with all labels in $V(H_0)$.

Let $P_1$ and $P_2$ be any consecutive segments of $C$ satisfying the
conclusion of Observation~\ref{obs:run}, separated by $f=uv\in M$, with
first attachment $x\ne u$ on $P_1$ and last attachment $y\ne v$ on $P_2$.
Choose distinct labels $t$ and $s$ at $x$ and $y$, respectively, and let
$P=C[y,x]$. Joining $x$ and $y$ via $xt$, a $(t,s)$-path in $H_0$ through
$e$, and $sy$, together with $P$, yields a good cycle $C'$ omitting only
$f$. Denote the objects of Lemma~\ref{lem:profile} for $(C',f)$ with primes,
and let $P_1'$ and $P_2'$ be the segments of $C'$ containing $x$ and $y$,
respectively. Then $P_1'$ and $P_2'$ are the two segments of $C'$ incident
with $e$, while the remaining $q-2$ segments of $C$ and $C'$ coincide.

Notice that both $H_0$ and $H_0'$ are disjoint from $P$, and
$V(H_0)\cap V(H_0')=\emptyset$. Indeed, if $r=2$, then
$V(H_0)\subseteq V(C')$ while $V(H_0')\cap V(C')=\emptyset$. If $r\geq 3$,
then $H=H_0$ by Lemma~\ref{lem:profile}, and every vertex of
$V(C)\setminus V(C')$ has neighbors in $H_0$ only in $\{t,s\}\subseteq V(C')$,
so any vertex of $V(H_0)\setminus V(C')$ is isolated from $f$ in $G-C'$ and
hence cannot lie in $H'$.

\begin{claim}\label{claim:new-gaps}
The successor $w$ of $x$ on $C$ belongs to $V(H_0')$, and if $P_1$ is
common on $C$, then $P_1'$ is common on $C'$ with attachment $x$. The
analogous statements hold for $y$ and its predecessor on $C$.
\end{claim}

\begin{subproof}
Note that $C[w,u]$ lies in $H'$. If $w\notin V(H_0')$, then
Lemma~\ref{lem:profile} applied to $C'$ forces $V(H_0')=\{u,v\}$ and
$w\in V(H'_u)$. Since $xw\in E(G)$, Lemma~\ref{lem:profile} gives
$xu\in E(G)$, and replacing $C[x,u]$ by $xu$ produces a shorter good cycle
omitting only $e$, contradicting the minimality of $|V(C)|$. Thus
$w\in V(H_0')$.

Suppose next that $P_1$ is common on $C$. Then $w$ has no neighbor in
$H_0$. If $P_1'$ is not common on $C'$, then since $xw\in E(G)$ and
$w\in V(H_0')$, Lemma~\ref{lem:profile} implies that $P_1'$ is a
$w$-segment of $C'$. Hence $w$ has a neighbor $x'\ne x$ on $P_1'$. Since
$V(P_1')\setminus V(P_1)\subseteq V(H_0)$ and $w$ has no neighbor in $H_0$,
$x'$ must precede $x$ on $P_1$. Replacing $C[x',w]$ by $x'w$ then shortens
$C$ while still omitting only $e$, a contradiction. The argument for $y$
and its predecessor on $C$ is symmetric. This proves
Claim~\ref{claim:new-gaps}.
\end{subproof}

We now compare $C$ and $C'$ on their $q-2$ unchanged segments. On the $C$
side, retain the mark on every unchanged common segment, and on each
unchanged $c$-segment retain both marks if neither $P_1$ nor $P_2$ is a
$c$-segment, and retain no mark otherwise. Apply the same rule on the $C'$
side with respect to $P_1'$ and $P_2'$. Every retained mark on the $C$ side
can be joined to $x$ (and likewise to $y$) by a path through $e$ whose
internal vertices lie in $H_0$, since we can pick distinct neighbors in
$H_0$ for the two vertices (a common attachment is adjacent to all of
$H_0$, and otherwise their labels differ). By Claim~\ref{claim:new-gaps},
$x$ and $y$ are attachments of $H_0'$ on $P_1'$ and $P_2'$, respectively,
so every retained mark on the $C'$ side can similarly be joined to $x$ or
$y$ by a path through $f$ whose internal vertices lie in $H_0'$.

We claim that each unchanged segment has at most $2$ retained marks in
total, counting a vertex marked on both sides twice. Otherwise, some
unchanged segment contains distinct vertices $z$ and $z'$, in this order
along $P$, that carry a retained mark on one side and a retained mark on
the other side. Then we can join $x$ to $z$ and $y$ to $z'$ through $H_0$
and $H_0'$, respectively (or through $H_0'$ and $H_0$, respectively), so
that one path contains $e$ and the other contains $f$. Together with
$P[y,z]$ and $P[z',x]$, these two paths form a cycle in $G$ through $M$, a
contradiction. Thus the total number of retained marks over all $q-2$
unchanged segments is at most $2(q-2)$.

Suppose that $C$ has at least one common segment. By
Observation~\ref{obs:run}, we may choose $P_1$ and $P_2$ so that at least
one of them is common, and then at least one of $P_1'$ and $P_2'$ is also
common by Claim~\ref{claim:new-gaps}. On either side, if both changed
segments are common, then every unchanged segment retains at least $1$ mark
and at least two unchanged segments retain $2$ marks, giving at least $q$
retained marks. If exactly one changed segment is common, let $h$ be
the number of labels on the side under consideration and let $n$ be
the number of noncommon segments of each label, as given by
Lemma~\ref{lem:profile}. Among the unchanged segments, $n-1$ have
the excluded label and retain no marks, while $(h-1)n$ retain two
marks each. The others retain one mark each. The total is therefore
$(q-2)+(h-1)n-(n-1)=q-1+(h-2)n\geq q-1$.
Thus each side has at least $q-1$ retained marks, so
$2(q-1)\leq 2(q-2)$, a contradiction. Therefore, $C$ has no common segment.

Suppose next that $r\geq 3$. Since $C$ has no common segment,
Lemma~\ref{lem:profile} implies that each label in $V(H_0)$ appears on
exactly one segment and $q=r$. Here any pair of consecutive segments $P_1$
and $P_2$ satisfies Observation~\ref{obs:run}. Every unchanged segment
retains $2$ marks on the $C$ side, and therefore retains $0$ marks on the
$C'$ side. It follows that no unchanged segment of $C'$ is common, and for
every $c\in V(H_0')$, at least one of $P_1'$ and $P_2'$ must be a
$c$-segment (since $C'$ has at least one $c$-segment and none of its
marks can be retained). This forces $|V(H_0')|=2$, so $V(H_0')=\{u,v\}$. By
Claim~\ref{claim:new-gaps}, the successor of $x$ on $P_1$ and the
predecessor of $y$ on $P_2$ belong to $V(H_0')=\{u,v\}$, so they must be
$u$ and $v$, respectively. Since this holds for every pair of consecutive
segments of $C$, the attachments on every segment of $C$ are its two
endpoints. Since the two attachments on each segment are consecutive by
Lemma~\ref{lem:profile}, every segment of $C$ is a single edge.

Fix one such exchange. Since $q=r\geq 3$, there is an unchanged segment
$x_1y_1$, ordered along $P$. By reversing the orientations of $C$ and $C'$
if necessary (which swaps $u$ with $v$, $x$ with $y$, and $x_1$ with
$y_1$), we may assume that $x_1y_1$ is a $u$-segment of $C'$, so
$ux_1,uy_1\in E(G)$. Since $v$ is the predecessor of $y$ on $P_2$, we also
have $yv\in E(G)$. Joining $x$ to $x_1$ through $e$ in $H_0$ and joining
$y$ to $y_1$ via the path $yvuy_1$, together with $P[y,x_1]$ and
$P[y_1,x]$, gives a cycle in $G$ through $M$, a contradiction.

Therefore, $r=2$. Since $e=ab$ is a bridge of $H$, $a$ and $b$ have no
common neighbor outside $C$. Since $C$ has no common segment, $a$ and $b$
have no common neighbor on $C$ either. Hence $N(a)\cap N(b)=\emptyset$.
This completes the proof of Lemma~\ref{lem:noshare}.
\end{proof}

\begin{corollary}\label{cor:bridge}
For every good cycle $C$ omitting only $e=ab\in M$, the edge $e$ is a
bridge of $G-C$, and $C$ has equally many $a$-segments and $b$-segments,
with at least one of each and no other segments.
\end{corollary}

\begin{proof}
By Lemma~\ref{lem:profile}, if $|V(H_0)|\geq 3$ or $C$ had a common
segment, then $a$ and $b$ would have a common neighbor, contradicting
Lemma~\ref{lem:noshare}. Thus $|V(H_0)|=2$ and $C$ has no common segment,
and the remaining assertions follow from Lemma~\ref{lem:profile}. This
completes the proof of Corollary~\ref{cor:bridge}.
\end{proof}

It follows from Corollary~\ref{cor:bridge} that $q=k-1$ is even. Hence $k$
is odd, and therefore $G-M$ is connected by hypothesis.

\subsection{Exchanging two edges of \texorpdfstring{$M$}{M}}
\label{sec:exchange}

Let $\mathcal C$ be the family of shortest good cycles among all good
cycles of $G$ omitting one edge of $M$ (allowing the omitted edge to vary).
For $C\in\mathcal C$ omitting $e=ab$, color every vertex on a $c$-segment
of $C$ with color $c$, for each $c\in\{a,b\}$. An edge $f\in E(C)\cap M$ is
called \emph{bicolored} if its two endpoints have different colors. For a
bicolored edge $f$ of $C$ and $c\in\{a,b\}$, denote the endpoint of $f$ of
color $c$ by $f_c$, and denote the neighbor of $f_c$ on its segment of $C$
by $x_c(f)$. When $C$ is oriented, the bicolored edges alternate in
direction between the two colors. By Corollary~\ref{cor:bridge}, the number
of bicolored edges on $C$ is positive and even.

\begin{lemma}\label{lem:switch}
For every $C\in\mathcal C$ omitting $e=ab$, every bicolored edge $f$ of
$C$, and each $c\in\{a,b\}$, both $f_c$ and $x_c(f)$ are adjacent to $c$.
Moreover, replacing $f_a$ and $f_b$ in $C$ by $a$ and $b$, respectively,
yields a cycle $C_f\in\mathcal C$ omitting $f$.
\end{lemma}

\begin{proof}
Orient $C$ so that $f$ is directed from $f_a$ to $f_b$. Let $s$ be the
first neighbor of $a$ on the segment ending at $f_a$, and let $t$ be the
last neighbor of $b$ on the segment starting at $f_b$. By
Lemma~\ref{lem:profile}, $a$ and $b$ each have at least two neighbors on
their respective segments, so $s\ne f_a$ and $t\ne f_b$. Replacing $C[s,t]$
by $sabt$ yields a good cycle omitting only $f$. Since $C\in\mathcal C$,
the minimality of $|V(C)|$ implies that $C[s,t]$ has length at most $3$, so
$C[s,t]=sf_af_bt$. Hence $s=x_a(f)$ and $t=x_b(f)$. Furthermore, the other
neighbors of $a$ and $b$ on these two segments must be $f_a$ and $f_b$,
respectively. Since $|V(C_f)|=|V(C)|$, we have $C_f\in\mathcal C$. This
completes the proof of Lemma~\ref{lem:switch}.
\end{proof}

Choose $C\in\mathcal C$ maximizing the number $d$ of bicolored edges, and
let $e=ab$ be the edge of $M$ omitted by $C$.

\begin{lemma}\label{lem:local}
Let $f$ and $g$ be distinct bicolored edges of $C$. Suppose that either
$d=2$ or $f$ and $g$ are directed in the same way along $C$. Then for each
$c\in\{a,b\}$, $f_c$ is adjacent to every vertex in
$\{c,x_c(g)\}\setminus V(f)$, and symmetrically $g_c$ is adjacent to every
vertex in $\{c,x_c(f)\}\setminus V(g)$.
\end{lemma}

\begin{proof}
On $C_f$, color every vertex on an $f_c$-segment with color $c$, for each
$c\in\{a,b\}$. Since $af_a,bf_b\in E(G)$ by Lemma~\ref{lem:switch}, the two
segments of $C_f$ incident with $ab$ receive the same colors as the two
corresponding segments of $C$. We show that the two segments of $C_f$
incident with $g$ also retain their colors from $C$.

If $d=2$, then $C_f\in\mathcal C$ also has exactly two bicolored edges by
Corollary~\ref{cor:bridge} and the maximality of $d$. Thus on both $C$ and
$C_f$, the segments form one contiguous run of $q/2$ segments of color $a$
and one contiguous run of $q/2$ segments of color $b$. Since the two
segments incident with $ab$ on $C_f$ retain their opposite colors from $C$,
both runs are unchanged, so every segment retains its color.

Suppose now that $d\geq 4$, and orient $C$ so that both $f$ and $g$ are
directed from color $a$ to color $b$. Note that the segment ending at $g_a$
is unchanged in $C_f$. If this segment had color $b$ on $C_f$, then $f_b$
would have at least two neighbors on it, and hence a neighbor $z$ strictly
before $g_a$ on this segment. By Lemma~\ref{lem:switch}, we have
$ag_a,bx_b(f)\in E(G)$. Then
\[
 C[x_b(f),z]\cup zf_b\cup\overleftarrow{C[g_a,f_b]}
 \cup g_aabx_b(f)
\]
is a cycle in $G$ through $M$, since it deletes from $C$ only $f_bx_b(f)$
and the subpath from $z$ to $g_a$ inside a single segment, a contradiction.
Reversing the orientation of $C$ and swapping $a$ and $b$ shows that the
segment starting at $g_b$ also retains color $b$ on $C_f$.

It follows that $g$ is bicolored on $C_f$ with the same endpoint colors as
on $C$. If $x_c(g)\notin V(f)$, then $x_c(g)$ remains the neighbor of $g_c$
on its segment in $C_f$, so Lemma~\ref{lem:switch} applied to $C_f$ gives
$f_cx_c(g)\in E(G)$. Also $cf_c\in E(G)$ by Lemma~\ref{lem:switch} applied
to $C$. The statement for $g_c$ follows by interchanging $f$ and $g$. This
completes the proof of Lemma~\ref{lem:local}.
\end{proof}

\subsection{Completing the proof}
\label{sec:final}

\begin{proof}[Proof of Theorem~\ref{thm:main}]
Let $C\in\mathcal C$ be the cycle chosen above, with $d$ bicolored edges
and omitted edge $e=ab$. Since $G-M$ is connected, we can choose a shortest
path $P$ in $G-M$ between the two color classes on $C$, with endpoints $z$
of color $a$ and $w$ of color $b$. By the minimality of $|V(P)|$, all
internal vertices of $P$ lie outside $V(C)$. Moreover, $P$ is disjoint from
the component $H$ of $G-C$ containing $ab$. Indeed, by
Corollary~\ref{cor:bridge}, $ab$ is a bridge of $H$, and by
Lemma~\ref{lem:profile} the two components $H_a$ and $H_b$ of $H-ab$ have
neighbors on $C$ only of colors $a$ and $b$, respectively, while $P$ avoids
$ab\in M$. Furthermore, $z$ and $w$ are not consecutive on $C$. Otherwise,
$f=zw$ belongs to $E(C)\cap M$ and is bicolored. By Lemma~\ref{lem:switch},
$V(C_f)=(V(C)\setminus\{z,w\})\cup\{a,b\}$. Since the interior of $P$
avoids both $C$ and $H$, the path $P$ joins $z$ and $w$ in $(G-C_f)-f$,
contradicting Corollary~\ref{cor:bridge} applied to $C_f$.

By Lemma~\ref{lem:profile}, we can choose a neighbor $z'\ne z$ of $a$ on
the segment containing $z$, and a neighbor $w'\ne w$ of $b$ on the segment
containing $w$. Orient $P$ from $z$ to $w$, and orient $C$ so that $w$
precedes $w'$ on their segment. If $z$ precedes $z'$ on their segment, then
\[
 C[z',w]\cup\overleftarrow P\cup\overleftarrow{C[w',z]}\cup w'baz'
\]
is a cycle in $G$ through $M$, since the two deleted subpaths of $C$ lie
within single segments, a contradiction. Thus $z'$ precedes $z$ on their
segment, so $z',z,w,w'$ appear in this cyclic order along $C$. Define
$C_1=C[z,w]\cup\overleftarrow P$ and $C_2=C[w',z']\cup z'abw'$. Then $C_1$
and $C_2$ are vertex-disjoint cycles in $G$ that together cover $M$.

Since $C[z,w]$ and $C[w',z']$ each have endpoints of different colors, each
of them contains an odd number of bicolored edges of $C$, and together they
contain all $d$ bicolored edges of $C$. If $d\geq 4$, then one of the two
subpaths contains at least $3$ bicolored edges and hence contains bicolored
edges of both directions, while the other contains at least $1$, so we can
choose a bicolored edge $f$ on $C[z,w]$ and a bicolored edge $g$ on
$C[w',z']$ directed in the same way along $C$. If $d=2$, let $f$ and $g$ be
the unique bicolored edges on $C[z,w]$ and $C[w',z']$, respectively. In
both cases, Lemma~\ref{lem:local} applies to $f$ and $g$.

Since $z$ and $w$ are not consecutive on $C$, we cannot have
$\{z,w\}=V(f)$, so we can choose $c\in\{a,b\}$ such that
$f_c\notin\{z,w\}$. Let $f_cx$ be the edge of $C_1$ incident with $f_c$
other than $f$, and let $g_cy$ be the edge of $C_2$ incident with $g_c$
other than $g$. Since $f_c\notin\{z,w\}$, we have $x=x_c(f)$. Similarly,
$y=x_c(g)$ if $g_c\notin\{w',z'\}$, and $y=c$ if $g_c\in\{w',z'\}$. Since
$V(C_1)\cap V(C_2)=\emptyset$, we have $x\notin V(g)$ and $y\notin V(f)$.
Therefore, Lemma~\ref{lem:local} gives $xg_c,yf_c\in E(G)$. Deleting
$f_cx$ from $C_1$ and $g_cy$ from $C_2$ leaves two vertex-disjoint paths
with endpoint pairs $\{f_c,x\}$ and $\{g_c,y\}$. Neither deleted edge
belongs to $M$. Adding $xg_c$ and $yf_c$ joins these paths into a single
cycle through $M$, a contradiction. This completes the proof of
Theorem~\ref{thm:main}.
\end{proof}

\section*{Declaration}
\noindent\textbf{Conflict of interest.}
The authors declare that they have no known competing financial interests
or personal relationships that could have influenced the work reported in
this paper.

\smallskip

\noindent\textbf{Data availability.}
Data sharing is not applicable since no datasets were generated or analyzed
in this study.

\section*{Declaration on the use of generative AI}

The authors first proved the conjecture for $k=6$ and $k=7$, and then
extended the result up to $k=10$ through interaction with ChatGPT. With the assistance of ChatGPT, the authors further developed the core ideas
based on the hopping lemma to complete the general proof. Generative AI
tools were also used to assist in checking proofs and polishing the
exposition of this paper. The authors have carefully reviewed all outputs
from these tools and take full responsibility for the mathematical content
of the manuscript.
The complete Lean source code, the paper-to-Lean correspondence table, the
pinned Lean and Mathlib versions, and the automated verification workflow are available at
https://github.com/CNLCL0130/Lovasz-Woodall-Lean.
{\small\raggedright

}

\end{document}